\documentclass[11pt,reqno,a4paper]{amsart}
\usepackage[width=157mm,height=235mm,centering,headsep=6mm]{geometry}
\usepackage{amsmath,amssymb,mathtools,booktabs,microtype}
\usepackage{xcolor}
\definecolor{ink}{RGB}{24,64,98}
\usepackage[colorlinks=true,linkcolor=ink,citecolor=ink,urlcolor=ink,
  pdfauthor={Nurgissa Yessirkegenov},
  pdftitle={Sharp Rellich inequalities on the half-space and three conjectures on Rellich--Poincar\'e inequalities}]{hyperref}
\usepackage{bookmark}
\numberwithin{equation}{section}
\newtheorem{theorem}{Theorem}[section]
\newtheorem{lemma}[theorem]{Lemma}
\newtheorem{proposition}[theorem]{Proposition}
\newtheorem{corollary}[theorem]{Corollary}
\newcommand{\R}{\mathbb R}
\newcommand{\Sn}{\mathbb S}
\newcommand{\half}{\mathbb R^n_+}
\newcommand{\Lap}{\Delta_\Sigma}
\newcommand{\Nzero}{\mathbb N_0}
\newcommand{\arxiv}[1]{\mbox{\href{https://arxiv.org/abs/#1}{arXiv:#1}}}
\allowdisplaybreaks[1]
\title[Sharp Rellich and Rellich--Poincar\'e inequalities]
{Sharp Rellich inequalities on the half-space\\
and three conjectures on Rellich--Poincar\'e inequalities}
\author[N. Yessirkegenov]{Nurgissa Yessirkegenov}
\address{KIMEP University, Almaty, Kazakhstan}
\email{nurgissa.yessirkegenov@gmail.com}

\begin{document}
\begin{abstract}
We determine the best constant $C_n$ in the Rellich inequality on the half-space
\[
 \int_{\half}|\Delta u|^2\,dx
 \ge C_n\int_{\half}\frac{|u|^2}{|x|^4}\,dx,
 \qquad u\in C_c^\infty(\half),\quad n\ge2.
\]
Caldiroli and Musina \cite{CM12,CM26a} identified the angular problem and noted
that the exact value of $C_n$ was unknown.
We prove that $C_n=s_n^2$, where $s_n$ is the
unique solution of
\[
 G_{n/2}(1+s_n)=G_{n/2}(1-s_n),
 \qquad \frac{n^2-4}{4}<s_n<\frac{n(n+4)}4,
\]
with
\[
 G_j(w)=
 \frac{\Gamma\bigl((j+\sqrt w)/2\bigr)
       \Gamma\bigl((j-\sqrt w)/2\bigr)}
      {\Gamma\bigl((j-1+\sqrt w)/2\bigr)
       \Gamma\bigl((j-1-\sqrt w)/2\bigr)}.
\]
The function $s\mapsto G_{n/2}(1+s)-G_{n/2}(1-s)$
is strictly decreasing on the indicated interval,
allowing computation of $C_n$ to arbitrary precision by bisection.
The same sharp constant holds on bounded domains with differentiable
boundary at the singularity and contained in the tangent half-space,
including balls tangent to the origin.
The lowest eigenvalue of the associated clamped problem on the hemisphere
is simple, with a positive eigenfunction strictly increasing with
height above the equator.
The gap between the Dirichlet and Navier constants is asymptotic to
$n^{5/2}/\sqrt{\pi}$ as $n\to\infty$. For weights $|x|^\alpha$ and $|x|^{\alpha-4}$
we determine the sharp constant for every real $\alpha$ and all
symmetry transitions of the angular minimizers. For $n\ge3$ the
minimizing tangential harmonic degree runs through all nonnegative
integers as $|\alpha-2|$ increases. At $(\alpha-2)^2=(n+2k)^2+4$,
$k\ge1$, the sharp constant is $(n+2k)^2$ and degrees $0$ through $k$
minimize simultaneously. In dimension two the minimizing symmetry
alternates between even and odd, with both symmetries minimizing
at the switching values.

We also settle three conjectures of Caldiroli and Musina
\cite[pp.~4--5]{CM26a} on Rellich--Poincar\'e inequalities. We prove finiteness
of the critical parameter on every bounded $C^2$ domain with a
boundary singularity.
We disprove both conjectures of
nonattainment at the critical parameter by constructing, for a boundary
singularity in dimensions $n\ge2$ and an interior singularity in
dimensions $n\ge5$, smooth bounded connected domains
on which the infimum is attained and every real minimizer changes
sign. For $n\ge3$ the domains can be chosen diffeomorphic to a ball.
Thus, nonattainment at the critical parameter in the Hardy--Poincar\'e
problem does not extend to its fourth-order counterpart, even on such
domains.
\end{abstract}
\maketitle

\section{Introduction and main results}\label{sec:intro}

Let $\half=\{x\in\R^n:x_n>0\}$, $n\ge2$. We study the optimal
constant $C_n$ in
\begin{equation}\label{eq:basic}
 \int_{\half}|\Delta u|^2\,dx
 \ge C_n\int_{\half}\frac{|u|^2}{|x|^4}\,dx,
 \qquad u\in C_c^\infty(\half).
\end{equation}
The singularity lies at a single boundary point. The choice of test
functions imposes two conditions on the angular variable, namely
vanishing of the function and of its normal derivative on the equator.
These are the Dirichlet, or clamped, conditions for a fourth-order
operator. Removing the condition on the normal derivative changes the
best constant in every dimension.

The difference is already visible in the plane. On the upper semicircle
the first Dirichlet eigenfunction of the Laplace--Beltrami operator is
the height function $\omega_2$. It gives a zero Navier constant for
\eqref{eq:basic}. Its normal derivative does not vanish at either end
of the semicircle. By comparing the half-plane with a wider sector, Caldiroli and
Musina \cite[Section~4.3]{CM12} obtained $C_2>9/25$.
Our formula \eqref{eq:root} gives $C_2\simeq 3.61211324$.

The half-space constant $C_n$ also governs concentration at a
differentiable boundary point of a bounded domain. Two questions then
arise. Can one retain $C_n$ by adding a multiple of the squared $L^2$
norm to the left-hand side? For the smallest admissible multiple, can
equality hold for a nonzero function? These are the two boundary questions of Caldiroli and
Musina. In Section~\ref{subsec:questions} we also consider their
conjecture on attainment when the singularity is in the interior.

\subsection{The boundary singularity and previous results}
For $n\ge5$ the classical Rellich inequality \cite{Rellich} on
$\R^n$ has sharp constant $n^2(n-4)^2/16$:
\begin{equation}\label{eq:classical}
 \int_{\R^n}|\Delta u|^2\,dx
 \ge \frac{n^2(n-4)^2}{16}\int_{\R^n}\frac{|u|^2}{|x|^4}\,dx,
 \qquad u\in C_c^\infty(\R^n).
\end{equation}
The same value holds on any domain containing the origin, by extension by zero and dilation of
test functions into a ball about the origin. For smooth bounded domains
with an interior singularity, Gazzola, Grunau and Sweers
\cite[Theorem~2]{GGS} showed that one also recovers the same constant
under Navier boundary conditions. When the singularity is on the
boundary, the geometry of the domain and the choice of traces both
enter the problem.

The first-order analogue explains part of this dependence. On a cone
with spherical section $\Sigma$, the sharp Hardy constant is
$(n-2)^2/4+\lambda_1(\Sigma)$, where $\lambda_1(\Sigma)$ is the first
Dirichlet eigenvalue of $-\Delta_\Sigma$. On a hemisphere this gives
$n^2/4$. Fall and Musina \cite{FM} used the cone formula to study
Hardy--Poincar\'e inequalities at a boundary point. Barbatis, Filippas
and Tertikas \cite{BFT} obtained sharp Hardy and Hardy--Sobolev
inequalities under geometric assumptions near the singularity.
Their results motivate the corresponding fourth-order problem with
a point singularity on the boundary.

A related line of research concerns Rellich inequalities with the
distance $d(x)=\operatorname{dist}(x,\partial\Omega)$ in the weight.
Owen \cite{Owen} obtained the sharp constant $9/16$ in the inequality
with weight $d(x)^{-4}$ on bounded convex domains. Barbatis and
Tertikas \cite{BT06} generalized such estimates and established
refinements for distances to singular sets of different codimensions.
In a half-space, $d(x)=x_n\le |x|$, so the geometric inequality
implies the lower bound $C_n\ge9/16$. The sharp geometric
constant is independent of $n$, whereas $C_n$ depends on $n$.
Barbatis and Tertikas \cite{BT24} also established sharp Sobolev
improvements of the classical Rellich inequalities with a point
singularity in the full space. The open problem in Barbatis's survey
\cite{BarReview} concerns higher-order
inequalities with distance to the entire boundary and general
integrability exponent $p$. It is distinct from the single boundary
pole considered here. See also \cite{DP} for geometric Rellich
identities on a half-space.

To distinguish the two fourth-order problems, write
\begin{equation}\label{eq:weighted}
 C_{n,\alpha}=
 \inf_{0\ne u\in C_c^\infty(\half)}
 \frac{\displaystyle\int_{\half}|x|^\alpha|\Delta u|^2\,dx}
      {\displaystyle\int_{\half}|x|^{\alpha-4}|u|^2\,dx},
 \qquad \alpha\in\R.
\end{equation}
Thus, $C_n=C_{n,0}$. Let $C_{n,\alpha}^{\mathrm N}$ denote the analogous
infimum over functions smooth up to the boundary, compactly supported
away from the origin in $\overline{\half}$, and vanishing on
$\partial\half$. The normal derivative is free in this latter test class.
Caldiroli and Musina \cite[Theorem~4.4]{CM12} proved
\begin{equation}\label{eq:navier}
 C_{n,\alpha}>C_{n,\alpha}^{\mathrm N}
  =\min_{\ell\ge1}
     \left(\ell(\ell+n-2)+\gamma\right)^2,
 \qquad \gamma=\frac{(n-2)^2-(\alpha-2)^2}{4}.
\end{equation}
In particular, \eqref{eq:navier} gives $C_{n,0}^{\mathrm N}=(n^2-4)^2/16$.
The half-space estimates for the second-order operator with homogeneous
Dirichlet data in Metafune, Sobajima and Spina \cite{MSS} also impose
only the zero trace of $u$. The same distinction arises in the
fourth-order Hardy--Sobolev problem studied by Cheikh Ali \cite{CA},
where the boundary conditions are $u=\Delta u=0$.

The question of the sharp Dirichlet constant can be traced back at
least to the work of Caldiroli and Musina \cite{CM12}, first circulated
on 31 March 2011 and published in 2012. They formulated
\eqref{eq:weighted} for general cones, explicitly including the
half-space, and gave the strict comparison \eqref{eq:navier}.
Their Emden--Fowler transformation \cite[Section~3.2, proof of Theorem~3.1]{CM12}
identifies $C_{n,\alpha}$ with the minimum
\begin{equation}\label{eq:angular}
 \min_{0\ne\varphi\in H_0^2(\Sigma)}
 \frac{\displaystyle\int_\Sigma|-\Lap\varphi+\gamma\varphi|^2\,d\sigma}
      {\displaystyle\int_\Sigma|\varphi|^2\,d\sigma},
 \qquad \Sigma=\Sn^{n-1}_+ .
\end{equation}
The minimum in \eqref{eq:angular} is attained even though the original
quotient has no extremal in the natural homogeneous space
\cite[Proposition~2.2 and Theorem~3.3]{CM12}.
Replacing $H_0^2(\Sigma)$ by $H^2(\Sigma)\cap H_0^1(\Sigma)$ gives the
Navier problem, which is diagonal in the Dirichlet eigenbasis. In
$H_0^2(\Sigma)$ the additional trace condition couples different
Dirichlet eigenfunctions. This is the obstruction to reading the
minimum directly from the spectrum in \eqref{eq:navier}.

More than a decade after \cite{CM12}, Caldiroli and Musina returned
to this constant in their work on Rellich--Poincar\'e inequalities
\cite{CM26a}. They identify \eqref{eq:basic} as the model inequality for
concentration at a differentiable boundary point and point out on
page~4, immediately before Theorem~1.3, that its explicit value is
unknown. Their theorem identifies the concentration threshold and,
under a half-space containment hypothesis, the sharp constant of
the domain with $C_n$. In a companion paper \cite{CM26b} they study
attainment under perturbations of a cone. Thus, the general evaluation
of $C_n$, which was left unresolved in the earlier cone analysis,
is relevant to the sharp constants on bounded domains as well.
We reduce \eqref{eq:angular} to a scalar equation, identify the
minimizing angular mode, and specify an interval on which its root
exists and is unique.

\subsection{The sharp constant}
For $j\ge1$ and real $w$ define the meromorphic function
\begin{equation}\label{eq:G}
 G_j(w)=
 \frac{\Gamma\bigl((j+\sqrt w)/2\bigr)
       \Gamma\bigl((j-\sqrt w)/2\bigr)}
      {\Gamma\bigl((j-1+\sqrt w)/2\bigr)
       \Gamma\bigl((j-1-\sqrt w)/2\bigr)}.
\end{equation}
Gamma factors in the denominator are interpreted by means of the
entire reciprocal Gamma function. The expression is independent of
the sign of the square root. For $w<0$ the two factors in each product
are complex conjugates.

\begin{theorem}\label{th:main}
For every $n\ge2$ the best constant in \eqref{eq:basic} is
$C_n=s_n^2$, where $s_n$ is the unique solution of
\begin{equation}\label{eq:root}
 G_{n/2}(1+s_n)=G_{n/2}(1-s_n),
 \qquad
 \frac{n^2-4}{4}<s_n<\frac{n(n+4)}4.
\end{equation}
The first eigenvalue of the angular problem \eqref{eq:angular} for
$\alpha=0$ is simple. Its eigenfunction can be chosen in the form
$f(\omega_n)$, where $f(0)=f'(0)=0$ and $f'(t)>0$ for $0<t<1$.
Moreover,
\begin{equation}\label{eq:gap}
 C_n-\frac{(n^2-4)^2}{16}\sim\frac{n^{5/2}}{\sqrt\pi}
 \qquad\text{as } n\longrightarrow\infty .
\end{equation}
\end{theorem}

The difference of the two sides of \eqref{eq:root} is strictly
decreasing on the indicated interval, so the root can be computed
by bisection. Formula~\eqref{eq:gap} quantifies the strict inequality
in \eqref{eq:navier}. Although the absolute gap tends to infinity,
the relative excess over the Navier constant is asymptotic to
$16/(\sqrt{\pi}\,n^{3/2})$.

\begin{corollary}\label{cor:domains}
Suppose that $\Omega\subset\R^n$ is bounded, $0\in\partial\Omega$,
$\partial\Omega$ is differentiable at $0$, and $\Omega$ is contained
in the tangent half-space at $0$. Then
\[
 \inf_{0\ne u\in H_0^2(\Omega)}
 \frac{\displaystyle\int_\Omega|\Delta u|^2\,dx}
      {\displaystyle\int_\Omega |x|^{-4}|u|^2\,dx}=s_n^2.
\]
In particular, the formula holds for any ball tangent to the origin.
\end{corollary}
\begin{proof}[Proof of Corollary~\ref{cor:domains}]
After a rotation, \eqref{eq:basic} applied to the zero extension
gives the lower bound, first on
$C_c^\infty(\Omega)$ and then by density. For $u\in C_c^\infty(\half)$
the compact set $\operatorname{supp}u$ has positive distance from the
tangent plane. Differentiability at $0$ therefore gives
$\varepsilon\operatorname{supp}u\subset\Omega$ for all sufficiently
small $\varepsilon>0$. The quotient in \eqref{eq:weighted} with $\alpha=0$ is
unchanged for $u(\,\cdot\,/\varepsilon)$. Taking the infimum proves the reverse bound. This is the
domain comparison in \cite[Theorem~1.3]{CM26a}, with the value supplied
by Theorem~\ref{th:main}.
\end{proof}

\subsection{Relation to clamped plates and the weighted problem}
Expanding the numerator in \eqref{eq:angular} gives the energy of a
clamped plate with a term $2\gamma\int_\Sigma|\nabla_\Sigma\varphi|^2$
and an additive spectral shift $\gamma^2$. The sign of $\gamma$
distinguishes tension from compression. In Euclidean domains,
Antunes, Buoso and Freitas \cite{ABF} studied the spectrum under large
compression, while Freitas and Leylekian \cite{FL} treated extremal
problems under tension. For a related buckling problem on Euclidean
balls, De Coster, Nicaise and Troestler \cite{DNT} showed that the
first eigenvalue may lose simplicity and that first eigenfunctions
may change sign as the parameter varies. In the weighted problem
on the hemisphere we determine all the transition values and the
minimizing tangential degrees at each transition.

On spherical caps, Krist\'aly
\cite[Section~5, equation~(5.1)]{Kri} gave a hypergeometric equation for the
fundamental tone of the unshifted clamped plate. This covers
$\gamma=0$ in \eqref{eq:angular} for $n\ge3$, including the unweighted
case $n=4$. We give the precise change of variables in
Section~\ref{sec:examples}. For $n=2$ the corresponding ordinary
differential equation is the classical equation of a beam under axial
load \cite{Shaker}.

Our proof first uses the trial function $\omega_n^2$ to place the
clamped eigenvalue below the second Navier level, as in
\eqref{eq:bounds}. This proves simplicity
and axial symmetry without a fourth-order maximum principle. We then
factor the angular equation, evaluate the two boundary traces at the
equator, and use the second-order Green identity \eqref{eq:green} to select the root.
The large-dimensional gap in \eqref{eq:gap} follows from the location
of this root relative to the first pole of the Gamma quotient.

For large $|\alpha-2|$ the first angular eigenfunction need no longer
be invariant under rotations fixing the polar axis. Spherical
harmonics have long been used to identify sharp constants in
Hardy--Rellich inequalities, see for example \cite{TZ}. Berchio and
Caldiroli \cite[Section~3]{BC} consider the distinction between clamped and
Navier data for the related quotient with denominator
$\int |x|^{\alpha-2}|\nabla u|^2\,dx$. In \eqref{eq:weighted} we
decompose only in the variables parallel to the boundary. This leaves
both equatorial traces in each mode. A recurrence for the resulting
Gamma quotients determines which mode is lowest for every $\alpha$.

The following result describes the loss of symmetry. Here $k$ is
the degree of a spherical harmonic of the tangential direction
$\omega'/|\omega'|\in\Sn^{n-2}$, with $\omega=(\omega',\omega_n)$.
Degree zero means dependence only on $\omega_n$.

\begin{theorem}\label{th:switch}
Let $n\ge3$ and $q=(\alpha-2)^2/4$. If
$q<(n/2+1)^2+1$, only degree zero minimizes \eqref{eq:angular}.
For each integer $k\ge1$, only degree $k$ minimizes when
\[
 (n/2+k)^2+1<q<(n/2+k+1)^2+1 .
\]
At $q=(n/2+k)^2+1$, $k\ge0$, the sharp constant is
\begin{equation}\label{eq:exceptional}
 C_{n,\alpha}=(n+2k)^2,
\end{equation}
and the minimizing degrees are exactly $0,1,\ldots,k$.
\end{theorem}
Thus, whenever the sole minimizing degree is positive,
every real angular minimizer changes sign. Section~\ref{sec:weights} gives
the scalar equation for each interval, proves
Theorem~\ref{th:switch}, and treats the two parity classes in dimension
two.

\subsection{Three conjectures of Caldiroli and Musina}
\label{subsec:questions}
Let $\Omega\subset\R^n$ be bounded, with $0\in\partial\Omega$, and
assume that $\partial\Omega$ is differentiable at $0$. Caldiroli and
Musina \cite{CM26a} consider the infimum
\begin{equation}\label{eq:mu}
 \mu_\lambda(\Omega)=
 \inf_{0\ne u\in H_0^2(\Omega)}
 \frac{\displaystyle\int_\Omega|\Delta u|^2\,dx
             -\lambda\int_\Omega |u|^2\,dx}
      {\displaystyle\int_\Omega |x|^{-4}|u|^2\,dx},
 \qquad \lambda\in\R,
\end{equation}
and define
\begin{equation}\label{eq:critical}
 \lambda_\Omega^*=\inf\{\lambda\in\R:
               \mu_\lambda(\Omega)\text{ is attained}\}.
\end{equation}
By \cite[Theorems~1.1 and~1.3]{CM26a}, $\mu_\lambda(\Omega)\le C_n$
for every $\lambda$, and strict inequality ensures attainment.
For $\lambda>\lambda_\Omega^*$ the infimum is attained, whereas
$\mu_\lambda(\Omega)=C_n$ for $\lambda\le\lambda_\Omega^*$ if the
critical parameter is finite. When $\Omega$ lies in the tangent
half-space, their Theorem~1.3 gives a positive lower bound for
$\lambda_\Omega^*$. A general smooth domain may cross its tangent plane.

For the corresponding Hardy--Poincar\'e problem with a boundary
singularity, see Fall and Musina \cite{FM} and Fall \cite{Fal12a,Fal12b}.
In particular, Fall \cite{Fal12b} proved that on a smooth bounded
domain the critical parameter is finite and the infimum is attained
if and only if the parameter is strictly above this threshold.
In the fourth-order Rellich--Poincar\'e problem the threshold remains
finite, but the nonattainment property fails in general. As we show
below, attainment at the critical parameter is possible even on smooth
domains diffeomorphic to a ball.

Immediately after their Theorem~1.3, Caldiroli and Musina
\cite[p.~5]{CM26a} conjecture that $\lambda_\Omega^*$ is finite for
sufficiently smooth domains and that $\mu_{\lambda_\Omega^*}(\Omega)$
is never attained. We prove the first conjecture and give a
counterexample to the second.

\begin{theorem}\label{th:finite}
Let $\Omega\subset\R^n$, $n\ge2$, be a bounded domain with
$0\in\partial\Omega$. Suppose that $\partial\Omega$ is differentiable
at $0$ and that $\Omega$ admits an exterior tangent ball of radius $a$
there. Then for some $K_n>0$ depending only on $n$,
\begin{equation}\label{eq:remainder}
 \int_\Omega|\Delta u|^2\,dx
 \ge C_n\int_\Omega\frac{|u|^2}{|x|^4}\,dx
       -\frac{K_n}{a^4}\int_\Omega|u|^2\,dx,
 \qquad u\in H_0^2(\Omega).
\end{equation}
Moreover,
\begin{equation}\label{eq:threshold}
 \lambda_\Omega^*=
 \inf_{0\ne u\in H_0^2(\Omega)}
 \frac{\displaystyle\int_\Omega|\Delta u|^2\,dx
       -C_n\int_\Omega |x|^{-4}|u|^2\,dx}
      {\displaystyle\int_\Omega |u|^2\,dx}
 \ge -\frac{K_n}{a^4},
 \qquad \mu_{\lambda_\Omega^*}(\Omega)=C_n .
\end{equation}
In particular, $\lambda_\Omega^*$ is finite for every bounded $C^2$
domain with $0\in\partial\Omega$.
\end{theorem}

Here $C_n=s_n^2$ is given by Theorem~\ref{th:main}. Concentration
at the origin shows that no larger coefficient of the singular term
is possible in \eqref{eq:remainder}, even if the coefficient of
$\int_\Omega |u|^2\,dx$ is allowed to depend on $\Omega$.
A nonzero function attains $\mu_{\lambda_\Omega^*}(\Omega)$
if and only if it minimizes the quotient in \eqref{eq:threshold}.
The next result shows that this can occur.

\begin{theorem}\label{th:attainment}
For every $n\ge2$ there exists a bounded connected $C^\infty$ domain
$\Omega\subset\half$ with $0\in\partial\Omega$ such that
$\lambda_\Omega^*>0$ and $\mu_{\lambda_\Omega^*}(\Omega)=C_n$
is attained in $H_0^2(\Omega)$. The domain is symmetric about
$\{x_1=0\}$ and every real minimizer is odd in $x_1$ and hence
changes sign. For $n\ge3$ one can take $\Omega$ diffeomorphic to
a ball. For $n=2$ one can take an ellipse with finitely many
pairwise disjoint closed disks of equal radius removed, with
centres on its vertical diameter.
\end{theorem}

For $0\in\Omega$ and $n\ge5$ we use the same definitions
\eqref{eq:mu} and \eqref{eq:critical} of
$\mu_\lambda(\Omega)$ and $\lambda_\Omega^*$. The concentration
threshold is now the classical Rellich constant $n^2(n-4)^2/16$
in \eqref{eq:classical}.
Caldiroli and Musina \cite[Theorems~1.1 and~1.2]{CM26a} proved that
$\lambda_\Omega^*>0$ and that the infimum is attained for
$\lambda>\lambda_\Omega^*$. Just after (1.8) on page~4 of
\cite{CM26a} they conjectured that this strict inequality is also
necessary. The next result gives a counterexample in every
admissible dimension.

\begin{theorem}\label{th:interior}
For every $n\ge5$ there exists a bounded $C^\infty$ domain
$\Omega\subset\R^n$, diffeomorphic to a ball, containing the origin
and symmetric about $\{x_1=0\}$, for which
\[
 \mu_{\lambda_\Omega^*}(\Omega)=\frac{n^2(n-4)^2}{16}
\]
is attained in $H_0^2(\Omega)$. Every real minimizer is odd in
$x_1$ and hence changes sign.
\end{theorem}

In Section~\ref{sec:boundary} the logarithmic remainder
\eqref{eq:logrem} absorbs the change in the singular weight under
inversion in the exterior sphere. For the counterexamples in Section~\ref{sec:examplescrit}
it matters that taking absolute values need not preserve $H_0^2$.
Indeed, if $u\in C_c^\infty(\Omega)$ equals $x_1$ in a ball
centred on the symmetry plane, then $\partial_1|u|$ jumps across
the plane in that ball. Oddness excludes the first angular mode
and makes the critical form coercive by \eqref{eq:oddcoercive}.
We arrange the geometry so that the infimum over even functions
is strictly larger than the odd infimum. The key point is that a
smooth odd test function can be cut off near finitely many
$(n-2)$-dimensional sections of the symmetry plane at arbitrarily
small cost. For even functions the corresponding constraints
force both clamped traces on that plane in the limit.

\section{Reduction to the hemisphere}\label{sec:reduction}

We recall the reduction in \cite[Section~3]{CM12} to keep
track of the test space and the sharpness argument. Put
\[
 q=\frac{(\alpha-2)^2}{4},\qquad
 \gamma=\left(\frac n2-1\right)^2-q.
\]
In particular, $q=1$ for the unweighted problem. Write $r=|x|$,
$\omega=x/r$ and $y=\log r$, and set
\[
 u(r\omega)=r^{(4-n-\alpha)/2}v(y,\omega).
\]
This is a bijection of $C_c^\infty(\half)$ onto
$C_c^\infty(\R\times\Sigma)$. The denominator of \eqref{eq:weighted}
becomes $\int_{\R\times\Sigma}|v|^2\,dy\,d\sigma$. The polar formula for
the Laplacian gives
\[
 r^{(n+\alpha)/2}\Delta u
   =v_{yy}+(2-\alpha)v_y+\Lap v-\gamma v .
\]
Squaring and integrating by parts on the cylinder yields
\begin{align}
 \int_{\half}|x|^\alpha|\Delta u|^2\,dx
  ={}&\int_{\R\times\Sigma}|-\Lap v+\gamma v|^2\,dy\,d\sigma
       \notag\\
 &+\int_{\R\times\Sigma}\left(
 |v_{yy}|^2+2|\nabla_\Sigma v_y|^2
 +\frac{(n-2)^2+(\alpha-2)^2}{2}|v_y|^2\right)\,dy\,d\sigma .
 \label{eq:cylinder}
\end{align}
Indeed, all terms linear in $v_y$ in the cross products integrate
to zero, and the cross product of $v_{yy}$ and $-\gamma v$ contributes
$2\gamma\int |v_y|^2$. This proves the lower bound by the minimum in
\eqref{eq:angular}, applied at each $y$.

For the reverse bound take $\varphi\in C_c^\infty(\Sigma)$ and
$\eta\in C_c^\infty(\R)$ with $\int_\R\eta^2=1$. In
\eqref{eq:cylinder} use
\[
 v(y,\omega)=R^{-1/2}\eta(y/R)\varphi(\omega).
\]
The last integral in \eqref{eq:cylinder} is $O(R^{-2})$ as $R\to\infty$ for each fixed
$\varphi$. Passing to the limit and then using the density of
$C_c^\infty(\Sigma)$ in $H_0^2(\Sigma)$ proves \eqref{eq:angular}.
In particular, approximation of an angular minimizer followed by
this dilation gives a minimizing sequence in the original test class.

The angular minimum exists. For a minimizing sequence normalized in
$L^2$, the square root of the numerator in \eqref{eq:angular}
bounds $\|\Lap\varphi\|_2$ up to the fixed term $|\gamma|$. The Dirichlet elliptic estimate bounds the sequence in
$H^2$, and compactness in $L^2$ gives a minimizer. It satisfies
\begin{equation}\label{eq:plate}
 \begin{cases}
  (-\Lap+\gamma)^2\varphi=C_{n,\alpha}\varphi &\text{in }\Sigma,\\
  \varphi=\partial_\nu\varphi=0 &\text{on }\partial\Sigma .
 \end{cases}
\end{equation}
Here $\nu$ is the outward unit normal in the sphere. Standard elliptic
regularity for the clamped problem gives smoothness up to the equator.
If the minimum were zero, extension of $\varphi$ by zero across the
equator would solve $(-\Delta_{\Sn^{n-1}}+\gamma)\varphi=0$ weakly
on the sphere, since both traces vanish. Such a solution is analytic
and cannot vanish on a hemisphere unless it vanishes identically.
Thus, $C_{n,\alpha}>0$ for every $\alpha$. We take eigenfunctions to
be real, since the quotient in \eqref{eq:angular} splits into the energies and squared
norms of the real and imaginary parts.

\section{The first angular mode and its boundary traces}\label{sec:low}

\subsection{A direct symmetry argument}
We first work in the range
\begin{equation}\label{eq:lowrange}
 q<\frac{n^2}{4}+1,\qquad\text{equivalently}\qquad \gamma>-n .
\end{equation}
This includes $\alpha=0$ in every dimension. We use $t=\omega_n$ for
the height on the hemisphere. An axially symmetric function is a
function of $t$ alone. In dimension two this amounts to evenness about
the midpoint of the semicircle.

\begin{lemma}\label{lem:symmetry}
Under \eqref{eq:lowrange}, the first eigenvalue in \eqref{eq:plate}
is simple and its eigenfunction is axially symmetric. Moreover,
\begin{equation}\label{eq:bounds}
 (\gamma+n-1)^2<C_{n,\alpha}
 \le \gamma^2+\frac{8(n-1)(\gamma+n)}{3}
 <(\gamma+2n)^2 .
\end{equation}
\end{lemma}

\begin{proof}[Proof of Lemma~\ref{lem:symmetry}]
Odd reflection across the equator identifies the Dirichlet spectrum
of $-\Lap$ with the spherical harmonic levels
$\ell(\ell+n-2)$, $\ell\ge1$. Indeed, each such level has an odd
harmonic, for instance the restriction of
$\operatorname{Im}(x_1+i x_n)^\ell$. The first two distinct values
are $n-1$ and $2n$, and the first eigenspace is spanned by $t$.
Since $\gamma>-n$, one has $|\gamma+n-1|<\gamma+2n$. Expansion in
Dirichlet eigenfunctions therefore gives
\begin{equation}\label{eq:perp}
 \int_\Sigma|-\Lap\psi+\gamma\psi|^2\,d\sigma
   \ge(\gamma+2n)^2\int_\Sigma|\psi|^2\,d\sigma
 \quad\text{if }\psi\in H_0^2(\Sigma),\quad \int_\Sigma t\psi\,d\sigma=0 .
\end{equation}
On the full space $H_0^2(\Sigma)$ the same argument gives the lower
bound $(\gamma+n-1)^2$. Equality would require a multiple of $t$,
which has nonzero normal derivative at the equator. Attainment of
the minimum in \eqref{eq:angular} makes the inequality strict.

The function $t^2$ satisfies both boundary conditions in \eqref{eq:plate}. We have
\[
 -\Lap t^2=2nt^2-2,\qquad
 \frac{1}{|\Sigma|}\int_\Sigma t^2\,d\sigma=\frac1n,\qquad
 \frac{1}{|\Sigma|}\int_\Sigma t^4\,d\sigma=\frac{3}{n(n+2)},
\]
where the last two identities follow by integrating against the density
$(1-t^2)^{(n-3)/2}$ on $(0,1)$. Substitution in \eqref{eq:angular} gives
\[
 \frac{\int_\Sigma |(2n+\gamma)t^2-2|^2\,d\sigma}
      {\int_\Sigma t^4\,d\sigma}
 =\gamma^2+\frac{8(n-1)(\gamma+n)}3
 =(\gamma+2n)^2-\frac{4(n+2)(\gamma+n)}3 .
\]
The last expression is strictly below $(\gamma+2n)^2$ under \eqref{eq:lowrange}.
By \eqref{eq:perp}, no first eigenfunction is orthogonal to $t$.
Two independent first eigenfunctions would have a nonzero linear
combination orthogonal to $t$, which proves simplicity. Normalize
$\int_\Sigma t\varphi\,d\sigma=1$. Every orthogonal transformation
fixing $e_n$ preserves this normalization and \eqref{eq:plate}. Simplicity
then implies invariance under all such transformations.
\end{proof}

\subsection{The regular second-order solution}
It is useful to do the boundary calculation once in dimension $2j$,
where $2j\ge2$ is an integer. The present application has $j=n/2$.
In Section~\ref{sec:weights} a tangential harmonic of degree $k$ will
replace $j$ by $n/2+k$. The expression for
$-\Delta_{\Sn^{2j-1}}+(j-1)^2$ on a function of $t$ is
\begin{equation}\label{eq:operator}
 L_j f=-(1-t^2)f''+(2j-1)tf'+(j-1)^2f .
\end{equation}
Thus, \eqref{eq:plate} for an axially symmetric eigenfunction with
eigenvalue $s^2$ becomes $(L_j-q)^2 f=s^2 f$. Its two boundary conditions
are $f(0)=f'(0)=0$. At $t=1$ we require a solution smooth at the pole.

\begin{lemma}\label{lem:traces}
Let $F_j(t,w)$ be the regular solution of $L_jF=wF$ normalized by
$F_j(1,w)=1$. Then
\begin{align}
 F_j(0,w)&=\frac{\sqrt\pi\,\Gamma(j-1/2)}
  {\Gamma\bigl((j+\sqrt w)/2\bigr)\Gamma\bigl((j-\sqrt w)/2\bigr)},
 \label{eq:trace1}\\
 \partial_t F_j(0,w)&=\frac{-2\sqrt\pi\,\Gamma(j-1/2)}
  {\Gamma\bigl((j-1+\sqrt w)/2\bigr)\Gamma\bigl((j-1-\sqrt w)/2\bigr)} .
 \label{eq:trace2}
\end{align}
In particular, $G_j$ has simple poles at $(j+2r)^2$ and simple zeros
at $(j-1+2r)^2$, $r\in\Nzero$. On each real interval free of poles,
$G_j$ is strictly decreasing.
\end{lemma}

\begin{proof}[Proof of Lemma~\ref{lem:traces}]
With the change of variable $z=(1-t)/2$, the equation is Gauss's
hypergeometric equation. Its normalized regular solution is
\begin{equation}\label{eq:hyper}
 F_j(t,w)={}_2F_1\left(j-1-\sqrt w,\,j-1+\sqrt w\,;\,
                      j-\tfrac12\,;\,\frac{1-t}{2}\right).
\end{equation}
For clarity, the equation in $z$ is
$z(1-z)F_{zz}+[j-1/2-(2j-1)z]F_z+[w-(j-1)^2]F=0$.
The series in \eqref{eq:hyper} converges locally uniformly in $w$
for $0\le z\le1/2$ and its coefficients are polynomials in $w$.
Thus, the solution depends analytically on $w$. It is unique, since the Wronskian of two smooth
solutions multiplied by $(1-t^2)^{j-1/2}$ is constant and vanishes at
$t=1$. In dimension $2j=2$, regularity here includes evenness in the
geodesic coordinate about the pole.

Put $a=j-1-\sqrt w$, $b=j-1+\sqrt w$ and $c=(a+b+1)/2$.
Gauss's second summation theorem and the differentiation formula
\cite[formulas 15.4.28 and 15.5.1]{DLMF} give
\[
 {}_2F_1(a,b;c;1/2)
 =\frac{\sqrt{\pi}\,\Gamma(c)}
 {\Gamma((a+1)/2)\Gamma((b+1)/2)},\qquad
 \frac{d}{dz}{}_2F_1(a,b;c;z)=\frac{ab}{c}{}_2F_1(a+1,b+1;c+1;z).
\]
Applying the summation theorem also to the differentiated function and
using $\Gamma(z+1)=z\Gamma(z)$ proves \eqref{eq:trace1}--\eqref{eq:trace2}.
The two traces never vanish simultaneously. Their zeros give the
stated poles and zeros of $G_j$, including the simple zero at $w=0$
for $j=1$, where the two reciprocal Gamma factors have product
asymptotic to $-w/4$.

Away from the poles set $V(t,w)=F_j(t,w)/F_j(0,w)$. Then
$V(0,w)=1$ and, by \eqref{eq:trace1}--\eqref{eq:trace2},
$\partial_t V(0,w)=-2G_j(w)$. The differential part
of $L_j$ is in divergence form, since
\[
 (1-t^2)^{j-3/2}\bigl(L_j V-(j-1)^2 V\bigr)
 =-\frac{d}{dt}\left((1-t^2)^{j-1/2}\partial_t V\right).
\]
Differentiate $(L_j-w)V=0$ with respect to $w$, multiply the result
by $V$ and subtract the original equation multiplied by $\partial_wV$.
Integration gives
\begin{equation}\label{eq:green}
 -2G_j'(w)=\int_0^1 V(t,w)^2(1-t^2)^{j-3/2}\,dt>0 .
\end{equation}
The boundary term at $1$ vanishes by regularity, and
$\partial_w V(0,w)=0$. The normalization and the real coefficients
make $V$ real for real $w$, also when $w<0$.
\end{proof}

\begin{proposition}\label{prop:det}
For $s>0$, the equation $(L_j-q)^2f=s^2f$ has a nonzero regular
solution with $f(0)=f'(0)=0$ if and only if either
\begin{equation}\label{eq:match}
 G_j(q+s)=G_j(q-s)
\end{equation}
with both values finite, or both $q+s$ and $q-s$ are poles of $G_j$.
In either case the space of such solutions is one-dimensional.
\end{proposition}
\begin{proof}[Proof of Proposition~\ref{prop:det}]
The two factors have different spectral parameters. In fact,
$f_\pm=(f\pm (L_j-q)f/s)/2$ satisfy $L_j f_\pm=(q\pm s)f_\pm$
and $f=f_++f_-$. Thus, every regular solution is a linear combination
of $F_j(t,q+s)$ and $F_j(t,q-s)$. The two vectors consisting of their
values and first derivatives at $0$ must be linearly dependent.
If the values are both nonzero, equality of their logarithmic
derivatives is precisely \eqref{eq:match}, by
\eqref{eq:trace1}--\eqref{eq:trace2}. If one value vanishes,
its derivative is nonzero, so the other value must vanish as well.
In each admissible case the boundary matrix has rank one.
\end{proof}

\subsection{The root in the first interval}
Under \eqref{eq:lowrange}, \eqref{eq:bounds} with $j=n/2$
puts $s=\sqrt{C_{n,\alpha}}$ in the interval
\begin{equation}\label{eq:firstinterval}
 |j^2-q|<s<(j+1)^2-q .
\end{equation}
Here $q-s<j^2<q+s<(j+1)^2$. Neither argument is a pole.
Proposition~\ref{prop:det} proves existence of a root of
\eqref{eq:match} in this interval, and \eqref{eq:green} gives
\[
 \frac{d}{ds}\bigl(G_j(q+s)-G_j(q-s)\bigr)
 =G_j'(q+s)+G_j'(q-s)<0 .
\]
This proves uniqueness. Since $G_j$ is positive between its pole $j^2$
and its next zero $(j+1)^2$, \eqref{eq:match} also gives
\begin{equation}\label{eq:below}
 q-s<(j-1)^2 .
\end{equation}
Indeed, $G_j$ is nonpositive on $[(j-1)^2,j^2)$. Taking $q=1$
now proves \eqref{eq:root}. In particular, $s_2>1$, a fact useful
for the trigonometric form in Section~\ref{sec:examples}.

\subsection{Positivity and monotonicity}
We continue under \eqref{eq:lowrange} with $j=n/2$ and the root $s$
of \eqref{eq:match} in \eqref{eq:firstinterval}. Write
$F_\pm(t)=F_j(t,q\pm s)$. By \eqref{eq:operator} and $L_j F_\pm=(q\pm s)F_\pm$
at the pole,
\[
 F_\pm'(1)=\frac{q\pm s-(j-1)^2}{2j-1}.
\]
Hence $u=F_+'$ and $v=-F_-'$ are positive at $1$ by
\eqref{eq:firstinterval} and \eqref{eq:below}. Differentiation of
\eqref{eq:operator} gives the identity $(L_j F)'=L_{j+1}F'$.
Consequently,
\[
 L_{j+1}u=(q+s)u,\qquad L_{j+1}v=(q-s)v .
\]
By \eqref{eq:firstinterval}, both parameters are strictly below $(j+1)^2$, the first Dirichlet
eigenvalue of $-\Delta_{\Sn^{2j+1}_+}+j^2$. If either function had a
zero at $t_0\in[0,1)$, its restriction to the cap $t>t_0$ would be
a nontrivial Dirichlet eigenfunction there. Extension by zero in
$H^1$ contradicts the same first-eigenvalue bound. Thus, $u,v>0$
throughout $[0,1]$.

Subtracting the two equations in divergence form gives
\[
 \frac{d}{dt}\left[(1-t^2)^{j+1/2}(u'v-uv')\right]
     =-2s(1-t^2)^{j-1/2}uv<0 .
\]
The quantity in brackets vanishes at $1$, so $u/v$ is strictly
increasing on $(0,1)$. The function
\[
 f(t)=F_+(t)+\frac{u(0)}{v(0)}F_-(t)
\]
has $f'(0)=0$ by construction and $f(0)=0$ by \eqref{eq:match}
and the trace formulas \eqref{eq:trace1}--\eqref{eq:trace2}. Hence
\[
 f'(t)=v(t)\left(\frac{u(t)}{v(t)}-\frac{u(0)}{v(0)}\right)>0,
 \qquad 0<t<1 .
\]
This proves the asserted positivity and strict monotonicity, including
the unweighted case.

\subsection{The size of the Dirichlet--Navier gap}
To complete the proof of Theorem~\ref{th:main} take $q=1$ and write
\[
 j=n/2,\qquad \sqrt{1+s_n}=j+\delta_n,\qquad 0<\delta_n<1 .
\]
The last bounds follow from \eqref{eq:root}. Its left-hand side is
\[
 G_j(1+s_n)=
 \frac{\Gamma(j+\delta_n/2)}{\Gamma(j-1/2+\delta_n/2)}
 \frac{\Gamma(-\delta_n/2)}{\Gamma(-(1+\delta_n)/2)} .
\]
By the Gamma ratio asymptotic \cite[formula 5.11.13]{DLMF}, the first
factor is $\sqrt j\,(1+O(j^{-1}))$ uniformly for $0<\delta_n<1$.
On the other side of \eqref{eq:root}, putting
$z=(j-1+i\sqrt{s_n-1})/2$, we have
\[
 G_j(1-s_n)=\left|\frac{\Gamma(z+1/2)}{\Gamma(z)}\right|^2
   \sim |z|\sim \frac{j}{\sqrt2}.
\]
Here $s_n\sim j^2$ and the arguments of $z$ stay away from the negative
real axis. It follows that
\[
 \frac{\Gamma(-\delta_n/2)}{\Gamma(-(1+\delta_n)/2)}
       \sim\sqrt{j/2}.
\]
For any $\varepsilon>0$ this ratio is bounded on
$[\varepsilon,1)$, since it tends to zero at $1$. Thus,
$\delta_n\to0$. Using $\Gamma(-1/2)=-2\sqrt\pi$ and the residue of
$\Gamma$ at zero gives
\[
 \frac{\Gamma(-\delta_n/2)}{\Gamma(-(1+\delta_n)/2)}
   \sim\frac1{\sqrt\pi\,\delta_n},
 \qquad \delta_n\sim\sqrt{\frac{2}{\pi j}} .
\]
We conclude that
\[
 s_n-(j^2-1)=2j\delta_n+\delta_n^2\sim2\sqrt{n/\pi}.
\]
Multiplication by $s_n+j^2-1\sim n^2/2$ gives \eqref{eq:gap}.
This completes the proof of Theorem~\ref{th:main}.

\section{The sharp constant for all power weights}\label{sec:weights}

The previous section treats the range \eqref{eq:lowrange}. We now give the rest of the
formula. The index $m$ below locates $q$ between consecutive numbers
of the form $(n/2+k)^2+1$. This choice also determines the degree
of a minimizing tangential harmonic.

\begin{theorem}\label{th:all}
Let $n\ge2$, $\alpha\in\R$, and $q=(\alpha-2)^2/4$. The constant in
\eqref{eq:weighted} is $C_{n,\alpha}=s^2$, with $s>0$ given as follows.
\begin{enumerate}
\item[(i)] If $q<n^2/4+1$, take $j=n/2$. Then $s$ is the unique
solution of $G_j(q+s)=G_j(q-s)$ in
$|j^2-q|<s<(j+1)^2-q$. Only degree zero minimizes.
\item[(ii)] If $q=m^2+1$ for $m=n/2+k$ with $k\in\Nzero$, then
$s=2m$. All available degrees from $0$ to $k$, and only those,
minimize.
\item[(iii)] If $m^2+1<q<(m+1)^2+1$ for $m=n/2+k$, $k\in\Nzero$,
take $j=m$ when $n\ge3$. When $n=2$, take $j=1$ for odd $m$
and $j=2$ for even $m$. Then $s$ is the unique solution of
\begin{equation}\label{eq:weightroot}
 G_j(q+s)=G_j(q-s)
\end{equation}
subject to
\begin{equation}\label{eq:bracket}
 (m-1)^2<q-s<m^2,\qquad (m+1)^2<q+s<(m+2)^2 .
\end{equation}
Only degree $j-n/2$ minimizes.
\end{enumerate}
In dimension two the available degrees $0$ and $1$ mean respectively
even and odd symmetry under $x_1\mapsto -x_1$.
For each minimizing degree the profile multiplying a fixed tangential
harmonic is unique up to a scalar.
\end{theorem}

The two inequalities in \eqref{eq:bracket} are an explicit bracketing
rule. For example, at $n=3$ the first change of degree occurs at
$q=29/4$. At this value $C_{3,\alpha}=25$ and the first angular
eigenspace has basis
\[
 \omega_3^3,\quad \omega_1\omega_3^2,\quad \omega_2\omega_3^2 .
\]
For $29/4<q<53/4$ the minimizing degree is $1$. The two tangential
harmonics then give a two-dimensional first eigenspace.

\subsection{Separation in the tangential variables}
We prove Theorems~\ref{th:all} and \ref{th:switch} together.
Part~(i) of Theorem~\ref{th:all} was proved in Section~\ref{sec:low}.
To compare the other degrees, write
\[
 \omega=(\sqrt{1-t^2}\,\xi,t),\qquad \xi\in\Sn^{n-2},\quad 0<t<1 .
\]
For $n\ge3$ expand an angular minimizer in spherical harmonics of
$\xi$. A component of degree $\ell$ can be written as
\begin{equation}\label{eq:mode}
 (1-t^2)^{\ell/2}Y_\ell(\xi) f(t),\qquad
 -\Delta_{\Sn^{n-2}}Y_\ell=\ell(\ell+n-3)Y_\ell .
\end{equation}
Here $Y_\ell$ is a fixed element of an orthonormal basis of harmonics.
For $n=2$ use the two functions $1$ and $\xi$ on $\Sn^0=\{-1,1\}$,
of degrees $0$ and $1$. The angular derivative in $\xi$ then vanishes.

We justify regularity of $f$ at $1$. In the local coordinates
$\omega'=\rho\xi$ near the pole, project
$\varphi(\rho\xi,\sqrt{1-\rho^2})$ onto $Y_\ell$. The coefficient is a
smooth function of signed $\rho$ with parity $(-1)^\ell$. Its Taylor
terms of order less than $\ell$ vanish by orthogonality to polynomials
of lower degree. Division by $\rho^\ell$ therefore leaves a smooth
even function of $\rho$, hence a smooth function of $\rho^2=1-t^2$
up to the endpoint. Conversely, the prefactor in \eqref{eq:mode} is a
homogeneous harmonic polynomial in $\omega'$, so any smooth $f$
gives a smooth component at the pole. At the equator the clamped
conditions in \eqref{eq:plate} reduce to $f(0)=f'(0)=0$.

Substitution of \eqref{eq:mode} in
\[
 \Lap=(1-t^2)\partial_t^2-(n-1)t\partial_t+
              \frac{1}{1-t^2}\Delta_{\Sn^{n-2}}
\]
gives, with $j=n/2+\ell$,
\begin{equation}\label{eq:conjugate}
 (-\Lap+\gamma)\big[(1-t^2)^{\ell/2}Y_\ell f\big]
   =(1-t^2)^{\ell/2}Y_\ell (L_j-q)f .
\end{equation}
Indeed, the coefficient of $tf'$ is $n-1+2\ell$, and the constant
term is $\ell(\ell+n-2)+\gamma=(j-1)^2-q$. Applying
\eqref{eq:conjugate} twice reduces \eqref{eq:plate} to the equation of
Proposition~\ref{prop:det}. At least one projection of a minimizer is
nonzero. Conversely, every regular clamped solution in a single
degree gives an angular eigenfunction. It suffices, therefore, to find
the least admissible $s>0$ among these one-dimensional problems.

\subsection{Comparison of the boundary traces}
For fixed $q$ write
\[
 D_j(s)=G_j(q+s)-G_j(q-s).
\]
We record a consequence of \eqref{eq:green}. Suppose that the endpoints
$q\pm s_*$ are finite points of $G_j$ and that the interval
$(q-s_*,q+s_*)$ contains exactly one pole. Then
\begin{equation}\label{eq:compare}
 D_j(s_*)\ge0\quad\Longrightarrow\quad
 \text{there is no eigenvalue $s^2$ in this mode with $0<s<s_*$.}
\end{equation}
In fact, as long as $[q-s,q+s]$ contains no pole, strict decrease of
$G_j$ by \eqref{eq:green} gives $D_j(s)<0$. At the instant when a single endpoint is a
pole, Proposition~\ref{prop:det} excludes an eigenvalue. Once the pole
is in the interior, $D_j$ is strictly decreasing in $s$ up to $s_*$,
so that $D_j(s)>D_j(s_*)$ for all earlier $s$ in this last range.
If $q$ itself is a pole, only the last argument is needed.

To compare different degrees, substitute $\Gamma(z+1)=z\Gamma(z)$
in \eqref{eq:G}. This gives
\begin{equation}\label{eq:rec}
 4G_j(w)G_{j+1}(w)=(j-1)^2-w .
\end{equation}

\subsection{The transition values}
Let $q=m^2+1$ and $s_*=2m$, so that the two arguments $q-s_*$ and
$q+s_*$ are $(m-1)^2$ and $(m+1)^2$. Consider any available index
$j=n/2+\ell\le m$. If $m-j$ is even, both endpoints are zeros of
$G_j$ and $m^2$ is its only pole between them. Thus, $D_j(s_*)=0$,
and \eqref{eq:compare} excludes a smaller eigenvalue. If $m-j$ is odd,
both endpoints are poles and there is no pole strictly between them.
Proposition~\ref{prop:det} gives an eigenvalue at $s_*$ and strict
decrease of $G_j$ by \eqref{eq:green} excludes a smaller one.

For $j=m+1$ only the right endpoint is a pole, with none in the
interior. For $j>m+1$ the closed interval contains no pole. Neither
case gives an eigenvalue for $0<s\le s_*$. This proves part~(ii).
For the example $n=3$, $q=29/4$ above, each displayed cubic is a sum
of spherical harmonics of degrees one and three on $\Sn^2$. These
two levels give $(2-7)^2=(12-7)^2=25$, and the cubics satisfy both
clamped traces. The count of modes proves that they span.

\subsection{Between two successive transitions}
Let $m^2+1<q<(m+1)^2+1$ and take $j$ as in part~(iii).
The bracket \eqref{eq:bracket} is the open interval
\begin{equation}\label{eq:bracket2}
 \max\{q-m^2,(m+1)^2-q\}<s<
 \min\{q-(m-1)^2,(m+2)^2-q\}.
\end{equation}
It is nonempty by the strict inequalities on $q$. Since $m-j$ is an
even nonnegative integer, $G_j$ is negative on both
$((m-1)^2,m^2)$ and $((m+1)^2,(m+2)^2)$. It decreases from zero
to $-\infty$ on each. At the left end of \eqref{eq:bracket2},
either $G_j(q-s)$ tends to $-\infty$ or $G_j(q+s)$ tends to zero,
so $D_j$ is positive nearby. At the right end, either $G_j(q-s)$
tends to zero or $G_j(q+s)$ tends to $-\infty$, so $D_j$ is negative
nearby. Strict decrease by \eqref{eq:green} yields a unique root $s_*$.

Put $a=q-s_*$ and $b=q+s_*$. We have
\begin{equation}\label{eq:order}
 (m-1)^2<a<m^2<(m+1)^2<b<(m+2)^2,
 \qquad G_j(a)=G_j(b)<0 .
\end{equation}
For each available index $i=n/2+\ell\le m+1$, exactly one of $m^2$
and $(m+1)^2$ is a pole of $G_i$, and there is no other pole in
$[a,b]$. Higher indices have no pole in $[a,b]$, so strict decrease
excludes all $0<s\le s_*$ for these indices. By
\eqref{eq:compare}, it remains to show that $D_i(s_*)>0$ for each
competing index $i\le m+1$.

Suppose first that $n\ge3$, so $j=m$. Equation~\eqref{eq:rec} gives
\[
 D_{m+1}(s_*)=-\frac{b-a}{4G_m(a)}>0 .
\]
For the lower indices compare the ratios
\[
 R_i=\frac{G_i(b)}{G_i(a)},\qquad
 T_i=\frac{b-(i-1)^2}{a-(i-1)^2},\qquad n/2\le i\le m .
\]
The denominators are nonzero by \eqref{eq:order}. Each $T_i$ exceeds
one, and $T_i$ increases strictly with $i$. By \eqref{eq:rec},
\[
 R_m=1,\qquad R_i R_{i+1}=T_i\quad (i<m),\qquad
 R_i=\frac{T_i}{T_{i+1}}R_{i+2}\quad (i\le m-2).
\]
It follows by descending in steps of two that $0<R_i<1$ when
$m-i$ is positive and even. When $m-i$ is odd, we have
$R_i=T_i/R_{i+1}>1$. Also, the signs of $G_i(a)$ alternate by
\eqref{eq:rec}, starting with $G_m(a)<0$. Thus, in both cases
\[
 D_i(s_*)=G_i(a)(R_i-1)>0 .
\]

When $n=2$, the only indices are $1$ and $2$. By \eqref{eq:rec},
$4G_1(w)G_2(w)=-w$, so the competing index $i\ne j$ satisfies
\[
 D_i(s_*)=-\frac{b-a}{4G_j(a)}>0 .
\]
In each competing mode, strict positivity of $D_i(s_*)$ excludes
equality in \eqref{eq:match} as well. This proves part~(iii). The uniqueness assertion for each harmonic
follows from Proposition~\ref{prop:det}. Combining parts~(i)--(iii)
gives Theorem~\ref{th:switch}. In every open interval with positive
minimizing degree a real first eigenfunction changes sign, since its
mean in the tangential variable vanishes at every height.

\section{Special cases and numerical values}\label{sec:examples}

\subsection{The semicircle and the three-dimensional hemisphere}
For $n=2$ and $n=4$ the reflection and recurrence formulas for
$\Gamma$ applied to \eqref{eq:G} give
\[
 G_1(w)=-\frac{\sqrt w}{2}\tan\frac{\pi\sqrt w}{2},
 \qquad
 G_2(w)=\frac{\sqrt w}{2}\cot\frac{\pi\sqrt w}{2}.
\]
The identities hold by continuation at removable singularities.
Put $a=\sqrt{1+s_n}$ and $b=\sqrt{s_n-1}$ in these two dimensions.
For $n=2$, \eqref{eq:root} becomes
\begin{equation}\label{eq:beam}
 a\tan(\pi a/2)+b\tanh(\pi b/2)=0,\qquad 1<s_2<3 .
\end{equation}
Indeed, with $t=\cos\theta$ the semicircle is parametrized by
$-\pi/2<\theta<\pi/2$. The even solutions of
$(d^2/d\theta^2+1)^2u=s_2^2u$ are linear combinations of
$\cos(a\theta)$ and $\cosh(b\theta)$. Setting their combination and its
derivative equal to zero at $\pi/2$ gives \eqref{eq:beam}. This is
the symmetric vibration equation for a clamped beam under compression
in the present normalization. In dimension $n=4$ we obtain instead
\[
 a\cot(\pi a/2)=b\coth(\pi b/2),\qquad 3<s_4<8 .
\]

\subsection{The unshifted clamped plate}
For $n\ge3$ the shift $\gamma$ vanishes precisely when
$\alpha=n$ or $\alpha=4-n$. In this case $q=(n/2-1)^2$.
To compare with Krist\'aly \cite[equations (4.31)--(4.33) and (5.1)]{Kri},
take the spherical dimension there to be $n-1$, the curvature to be
$1$, the cap radius to be $\pi/2$ and $\lambda^2=s$. Then the two
parameters $\Lambda_\pm$ in that paper are $\sqrt{q\pm s}$.
With $z=(1-t)/2$, Euler's transformation
\cite[formula 15.8.1]{DLMF} applied to \eqref{eq:hyper} gives
\[
 F_{n/2}(t,w)=(1-z)^{(3-n)/2}
 {}_2F_1\left(\tfrac12-\sqrt w,\,\tfrac12+\sqrt w\,;\,
                    \tfrac{n-1}{2}\,;\,z\right).
\]
The prefactor is independent of $w$ and cancels from the difference
of logarithmic derivatives at $z=1/2$. This identifies the two root
equations. In particular, the equation for $C_4$ is a special case
of the spherical-cap result. The shift in \eqref{eq:angular} and the
comparison of tangential modes enter when passing to general weights.

\subsection{Numerical values of the sharp constants}

For illustration, Table~\ref{tab:values} gives the numerical
values of $s_n$ and $C_n$ for $2\le n\le10$, obtained by
applying the bisection method to \eqref{eq:root}.
For comparison, we also include the corresponding Navier
constants from \eqref{eq:navier}
\[
 C_{n,0}^{\mathrm N}=\frac{(n^2-4)^2}{16}.
\]
In particular, the sharp Dirichlet constant in dimension
two is approximately $3.612113$, whereas the Navier
constant vanishes.

\begin{table}[htbp]
\caption{The unweighted Dirichlet and Navier constants on $\half$.}
\label{tab:values}
\centering
\begin{tabular}{@{}rrrr@{}}
\toprule
$n$ & $s_n$ & $C_n=s_n^2$ & $C_{n,0}^{\mathrm N}$ \\
\midrule
 2 &  1.900556 &   3.612113 &   0 \\
 3 &  3.490398 &  12.182881 &   1.5625 \\
 4 &  5.538323 &  30.673019 &   9 \\
 5 &  8.055491 &  64.890932 &  27.5625 \\
 6 & 11.049103 & 122.082687 &  64 \\
 7 & 14.524065 & 210.948476 & 126.5625 \\
 8 & 18.483861 & 341.653111 & 225 \\
 9 & 22.931051 & 525.833121 & 370.5625 \\
10 & 27.867576 & 776.601774 & 576 \\
\bottomrule
\end{tabular}
\end{table}

\section{Finiteness of the critical parameter at a boundary point}
\label{sec:boundary}

In this section we write
\[
 Q(u)=\int |\Delta u|^2\,dx-C_n\int |x|^{-4}|u|^2\,dx
\]
and extend functions by zero when comparing different domains.
We first record the remainder that allows us to keep the coefficient
$C_n$ after inversion. The use of a conformal map to transfer a flat
estimate to a domain with an exterior tangent ball has a precedent
in the Hardy inequalities of Barbatis, Filippas and Tertikas \cite{BFT}.

The logarithmic remainder in \eqref{eq:logrem} follows by scaling
from the stronger Dirichlet inequality of Caldiroli and Musina
\cite{CM12} on truncated cones. We give a short direct proof.

\begin{proof}[Proof of Theorem~\ref{th:finite}]
Let $v\in C_c^\infty(B_R(0)\cap\half)$ and write
$v(r\omega)=r^{(4-n)/2}w(t,\omega)$ with $t=\log(R/r)$.
This change of the logarithmic coordinate merely reflects and
translates the cylinder in \eqref{eq:cylinder}. Taking $\alpha=0$
and applying \eqref{eq:angular} on every slice gives
\[
 Q(v)\ge\frac{(n-2)^2+4}{2}
 \int_0^\infty\int_\Sigma |w_t|^2\,d\sigma\,dt .
\]
The one-dimensional Hardy inequality in $t$ yields
\begin{equation}\label{eq:logrem}
 Q(v)\ge\frac{(n-2)^2+4}{8}
 \int_{B_R(0)\cap\half}
 \frac{|v(x)|^2}{|x|^4\log^2(R/|x|)}\,dx.
\end{equation}

Let $B_a(b)$ be the exterior tangent ball. Then $|b|=a$, and after
rotation we may suppose that $B_a(b)\subset\half$. The inversion
\[
 T(y)=b+\kappa(y)(y-b),\qquad \kappa(y)=\frac{a^2}{|y-b|^2},
\]
fixes $0$ and maps $\Omega$ into $B_a(b)\subset B_{2a}(0)\cap\half$.
It satisfies $T^2=\operatorname{id}$, $|\det DT|=\kappa^n$ and
$|T(y)|^2=\kappa(y)|y|^2$. For $u\in C_c^\infty(\Omega)$ let
$v(y)=\kappa(y)^{(n-4)/2}u(T(y))$. Then $v\in C_c^\infty(B_a(b))$
and $v$ vanishes near $b$. We have
\begin{equation}\label{eq:inversion}
 \|\Delta v\|_2^2=\|\Delta u\|_2^2,\qquad
 \int\frac{|u(x)|^2}{|x|^4}\,dx
   =\int\kappa^2\frac{|v(y)|^2}{|y|^4}\,dy,\qquad
 \|u\|_2^2=\int\kappa^4|v|^2\,dy .
\end{equation}
For the first identity use \eqref{eq:cylinder} with $\alpha=0$ on
the full sphere about $b$. The same integration by parts applies
since the functions vanish near $b$. With $\rho=|y-b|$ we have
\[
 \rho^{(n-4)/2}v(b+\rho\omega)
 =(a^2/\rho)^{(n-4)/2}u(b+(a^2/\rho)\omega).
\]
Thus, the cylindrical profiles differ by reflection in the coordinate
$\log(a/\rho)$, which preserves every integral in \eqref{eq:cylinder}.
The other identities in \eqref{eq:inversion} follow by change of variables.

Put $r=|y|$. For $r<a/2$,
$\kappa^2-1\le(1-r/a)^{-4}-1\le128r/a$. Since
$s\log^2(2/s)\to0$ as $s\downarrow0$, choose $0<d_n<1/2$ so that
\[
 128 C_n s\log^2(2/s)\le\frac{(n-2)^2+4}{8}
 \qquad(0<s<d_n).
\]
On $r<ad_n$, \eqref{eq:logrem} with $R=2a$ therefore controls the
integral of $C_n(\kappa^2-1)r^{-4}|v|^2$. For $r\ge ad_n$ use
$(\kappa^2-1)r^{-4}\le(ad_n)^{-4}\kappa^4$. By \eqref{eq:inversion}
it follows that
\[
 Q(u)=Q(v)-C_n\int(\kappa^2-1)r^{-4}|v|^2\,dy
 \ge -C_n(ad_n)^{-4}\|u\|_2^2.
\]
This proves \eqref{eq:remainder} with $K_n=C_nd_n^{-4}$. Applied
to differences of test functions, \eqref{eq:remainder} gives continuity
of the embedding into $L^2(\Omega,|x|^{-4}\,dx)$, so the inequality
extends to $H_0^2(\Omega)$ by density.

Denote the infimum on the right of \eqref{eq:threshold} by $\beta$.
It is bounded below by \eqref{eq:remainder} and above by any fixed
test quotient. As in the proof of Corollary~\ref{cor:domains}, dilate
a test function in the inward tangent half-space into $\Omega$.
Replacing $u$ by $u(\,\cdot\,/\varepsilon)$ multiplies the contribution
of the term with $\lambda$ in \eqref{eq:mu} by $\varepsilon^4$ and
leaves the other quotient unchanged. Hence, by sharpness in \eqref{eq:basic},
$\mu_\lambda(\Omega)\le C_n$ for every $\lambda$.

For $\lambda\le\beta$ the definition of $\beta$ in \eqref{eq:threshold} gives
$\mu_\lambda(\Omega)=C_n$. If $\lambda<\beta$, the quotient in
\eqref{eq:mu} is strictly greater than $C_n$ for every nonzero $u$.
If $\lambda>\beta$, then $\mu=\mu_\lambda(\Omega)<C_n$. We include
the compactness argument for this last case. Take a minimizing
sequence normalized by $\||x|^{-2}u_j\|_2=1$. Since
$\|u_j\|_2^2\le(\sup_\Omega |x|)^4$, the sequence is bounded in
$H_0^2(\Omega)$. Passing to a subsequence gives weak convergence
there and strong $L^2$ convergence to some $u$. Put $z_j=u_j-u$.
By weak convergence and continuity of the weighted embedding,
\[
 \|\Delta u_j\|_2^2=\|\Delta u\|_2^2+\|\Delta z_j\|_2^2+o(1),\qquad
 1=\||x|^{-2}u\|_2^2+\||x|^{-2}z_j\|_2^2+o(1).
\]
Using $Q(z_j)\ge\beta\|z_j\|_2^2=o(1)$ from \eqref{eq:threshold}, we get
\[
 \begin{aligned}
 \mu&\ge\|\Delta u\|_2^2-\lambda\|u\|_2^2
      +C_n(1-\||x|^{-2}u\|_2^2)\\
 &\ge \mu\||x|^{-2}u\|_2^2+C_n(1-\||x|^{-2}u\|_2^2).
 \end{aligned}
\]
Since $\mu<C_n$ and $\||x|^{-2}u\|_2^2\le1$, we must have
$\||x|^{-2}u\|_2^2=1$, and $u$ attains $\mu$.
This proves $\lambda_\Omega^*=\beta$ and \eqref{eq:threshold}.
At $\lambda=\beta$, a nonzero function attains \eqref{eq:mu}
precisely when $Q(u)=\beta\|u\|_2^2$.
\end{proof}

\section{Critical attainment for boundary and interior singularities}
\label{sec:examplescrit}

\subsection{The odd subspace and compactness}
The construction is the same for a boundary pole in dimension
$n\ge3$ and an interior pole in dimension $n\ge5$. We treat the
planar boundary case separately. Put $\gamma=n(n-4)/4$. We write $S$ for the angular
domain and $\Lambda$ for the sharp constant, so that
\[
 (S,\Lambda)=
 \begin{cases}
  (\Sn^{n-1}_+,C_n),&0\in\partial\Omega,\quad \Omega\subset\half,\quad n\ge2,\\
  (\Sn^{n-1},\gamma^2),&0\in\Omega,\quad n\ge5.
 \end{cases}
\]
All domains considered below are bounded, smooth and invariant
under reflection in $\{x_1=0\}$. Evenness and oddness refer to
this reflection. We extend functions by zero and set
\[
 Q(u)=\|\Delta u\|_2^2-\Lambda\||x|^{-2}u\|_2^2 .
\]
Let $\beta_{\rm odd}(\Omega)$ and $\beta_{\rm even}(\Omega)$ be the
infima of $Q(u)/\|u\|_2^2$ over the respective subspaces of
$H_0^2(\Omega)$, with $u\ne0$.

The point of imposing oddness is that on the hemisphere each odd
angular slice is orthogonal to $\omega_n$, and on the sphere it
has mean zero. In the first case we use \eqref{eq:perp} and
\eqref{eq:bounds}. In the second, the first nonzero eigenvalue of
$-\Delta_S$ is $n-1$ and $\gamma>0$. Thus, \eqref{eq:cylinder}
with $\alpha=0$ gives, for odd $u$,
\begin{equation}\label{eq:oddcoercive}
 \|\Delta u\|_2^2\ge B\||x|^{-2}u\|_2^2,\qquad
 B=\begin{cases}
  (\gamma+2n)^2 &\text{on the hemisphere},\\
  (\gamma+n-1)^2 &\text{on the sphere},
 \end{cases}
 \qquad B>\Lambda .
\end{equation}
The cylinder identity \eqref{eq:cylinder} also holds on the full
sphere, by the calculation in Section~\ref{sec:reduction}.
In the interior case smooth tests can first be cut off in
$B_\varepsilon(0)$, using a cutoff equal to one outside
$B_{2\varepsilon}(0)$. For a fixed smooth test the squared $H^2$
error is $O(\varepsilon^{n-4})$, by scaling. Density and passage
to odd parts give \eqref{eq:oddcoercive} on the stated space.

\begin{lemma}\label{lem:odd}
If $\beta_{\rm odd}(\Omega)<\beta_{\rm even}(\Omega)$, then
$\lambda_\Omega^*=\beta_{\rm odd}(\Omega)>0$ and
$\mu_{\lambda_\Omega^*}(\Omega)=\Lambda$ is attained. Every
minimizer is odd.
\end{lemma}

\begin{proof}[Proof of Lemma~\ref{lem:odd}]
Since both $Q$ and the squared $L^2$ norm split additively into
even and odd parts, the unrestricted infimum equals the odd
infimum, and equality requires the even part to vanish. By
\eqref{eq:oddcoercive},
\[
 Q(u)\ge(1-\Lambda/B)\|\Delta u\|_2^2\qquad (u\ \text{odd}).
\]
Poincar\'e's inequality gives positivity. An odd minimizing
sequence with $\|u_j\|_2=1$ is bounded in $H_0^2(\Omega)$ and,
along a subsequence, converges weakly there and strongly in $L^2$
to an odd function $u$ of norm one. The Rellich inequalities
\eqref{eq:basic} and \eqref{eq:classical}, in the respective cases,
give continuity of the weighted embedding. Hence
\[
 Q(u_j)=Q(u)+Q(u_j-u)+o(1)\ge Q(u)+o(1),
\]
so $u$ is a minimizer.

Write $\beta=Q(u)$. The inequality $Q(v)\ge\beta\|v\|_2^2$
and equality for $u$ give $\mu_\beta(\Omega)=\Lambda$, with the
same minimizers. At every $\lambda<\beta$ the quotient in
\eqref{eq:mu} is strictly larger than $\Lambda$ for each nonzero
$v$. Its infimum is at most $\Lambda$ by dilation at the pole,
as in Section~\ref{sec:boundary} for a boundary point and by
dilating full-space tests into a ball for an interior point.
Thus, no smaller parameter gives attainment, proving the claim.
\end{proof}

We next record the compactness needed for the even functions.
Let the supports of the zero extensions lie in a fixed ball
$B_{M/2}(0)$. Write
\[
 \tau=\log(M/r),\qquad u(r\omega)=r^{(4-n)/2}v(\tau,\omega).
\]
For $0<T\le\infty$ put, with all norms in the integrand taken on $S$,
\begin{equation}\label{eq:stripenergy}
 \mathcal E_T(v)=\int_0^T\left(
 \|v_{\tau\tau}\|_2^2+2\|\nabla_S v_\tau\|_2^2+
 (4+2\gamma)\|v_\tau\|_2^2+
 \|(-\Delta_S+\gamma)v\|_2^2\right)d\tau .
\end{equation}
By \eqref{eq:cylinder} and change of variables,
\begin{equation}\label{eq:cylmass}
 \|\Delta u\|_2^2=\mathcal E_\infty(v),\qquad
 \||x|^{-2}u\|_2^2=\int_0^\infty\|v\|_2^2\,d\tau,\qquad
 \|u\|_2^2=M^4\int_0^\infty e^{-4\tau}\|v\|_2^2\,d\tau .
\end{equation}
The identities in \eqref{eq:cylmass} extend by density to the zero
extensions under consideration. Indeed, for differences of tests
the Rellich inequality \eqref{eq:basic} or \eqref{eq:classical}
controls the $L^2$ norm of the profile, and the first identity in
\eqref{eq:cylmass} then controls its $H^2$ norm by \eqref{eq:stripenergy}
and the elliptic estimate on $S$. In the hemisphere case the angular traces remain clamped.

\begin{lemma}\label{lem:compact}
Let $u_j\in H_0^2(\Omega_j)$, where the domains all belong to
the same case above and lie in $B_{M/2}(0)$. If
$\sup_j Q(u_j)<\infty$, a subsequence converges strongly in
$L^2(\R^n)$ to some $u$ and weakly in $H^2$ on compact annuli
away from the origin. Its limiting profile $v$ satisfies
\begin{equation}\label{eq:truncated}
 \mathcal E_T(v)-\Lambda\int_0^T\|v\|_2^2\,d\tau
 \le\liminf_{j\to\infty}Q(u_j) \qquad (T<\infty).
\end{equation}
If $u$ vanishes near the origin, then $u\in H^2(\R^n)$ and
$Q(u)\le\liminf_j Q(u_j)$.
\end{lemma}

\begin{proof}[Proof of Lemma~\ref{lem:compact}]
Take a subsequence realizing the lower limit. By \eqref{eq:angular}
on the hemisphere and the constant spherical mode on the full sphere,
$\|(-\Delta_S+\gamma)\varphi\|_2^2\ge\Lambda\|\varphi\|_2^2$
on each admissible angular slice. Thus, truncating the integrals
in \eqref{eq:cylmass} using \eqref{eq:stripenergy},
we obtain
\[
 (4+2\gamma)\int_0^T\|(v_j)_\tau\|_2^2\,d\tau
 \le\mathcal E_T(v_j)-\Lambda\int_0^T\|v_j\|_2^2\,d\tau
 \le Q(u_j).
\]
Since $4+2\gamma>0$ and $v_j$ vanishes near $\tau=0$,
Cauchy--Schwarz gives $\|v_j(\tau,\cdot)\|_2^2
\le \tau Q(u_j)/(4+2\gamma)$. In particular,
\begin{equation}\label{eq:tail}
 \int_{|x|<Me^{-T}} |u_j|^2\,dx
 \le \frac{M^4 Q(u_j)}{4+2\gamma}
       \int_T^\infty \tau e^{-4\tau}\,d\tau
 \longrightarrow0
\end{equation}
uniformly in $j$.

For $T<\infty$ we have
$\mathcal E_T(v_j)\le [1+\Lambda T^2/(2(4+2\gamma))]Q(u_j)$. The
angular elliptic estimate and the mixed derivative term in
\eqref{eq:stripenergy} give an
$H^2$ bound there. A diagonal subsequence converges weakly in $H^2$
and strongly in $L^2$ on each such strip. This gives the asserted
weak convergence on annuli, also across the equator by clamped
zero extension, and \eqref{eq:tail} gives strong $L^2$ convergence
in the original variables. Weak lower semicontinuity of
$\mathcal E_T$ and strong $L^2$ convergence on the strip yield
\eqref{eq:truncated}. If $u$ vanishes near the pole, one annulus
contains its support in its interior, so $u\in H^2(\R^n)$ and
\eqref{eq:cylmass} gives the last assertion for $T$ large.
\end{proof}

For $g\in H_0^2(0,\ell)$ the derivative $g'$ has equal endpoint values
and mean zero. The periodic Wirtinger inequality for $g'$ and the
Dirichlet Poincar\'e inequality for $g$ give
\begin{equation}\label{eq:clampedinterval}
 \int_0^\ell |g''|^2\ge\frac{4\pi^2}{\ell^2}\int_0^\ell |g'|^2
 \ge\frac{4\pi^4}{\ell^4}\int_0^\ell |g|^2 .
\end{equation}

\subsection{A common construction in higher dimensions}
\label{subsec:geometry}
Write $x=(t,y,z)$, where $t=x_1$, $z=x_n$ and $y\in\R^{n-2}$.
Choose $L>1$ with $\Lambda/L^4<1$. We shall keep an odd test
function in the region $z>2L$ and narrow the domain near the
pole. This allows us to estimate the potential on the limiting
even function by its $L^2$ norm, independently of the size of
$\Lambda$.

The function $f(t)=t(1-t^2)^2$ belongs to $H_0^2(-1,1)$ and
\[
 \frac{\int_{-1}^1|f''|^2\,dt}{\int_{-1}^1|f|^2\,dt}
 =\frac{128/7}{256/3465}=\frac{495}{2}<250 .
\]
Choose an odd $g\in C_c^\infty(-1,1)$ with quotient below $250$
by approximation, and fix $0\ne\psi\in C_c^\infty(\R^{n-1})$.
For $U(t,y,z)=g(t)\psi(y/H,(z-R)/H)$ we have
\[
 \frac{\|\Delta U\|_2^2}{\|U\|_2^2}
 =\frac{\|g''\|_2^2}{\|g\|_2^2}
 +\frac{2}{H^2}\frac{\|g'\|_2^2\|\nabla\psi\|_2^2}
                         {\|g\|_2^2\|\psi\|_2^2}
 +\frac{1}{H^4}\frac{\|\Delta\psi\|_2^2}{\|\psi\|_2^2}.
\]
First fix $H$ large enough that this is less than $250$. Then
choose $R$ so large that $\operatorname{supp}U\subset D\cap\{z>2L\}$,
where
\[
 D=\left\{t^2+\frac{|y|^2+(z-R)^2}{a^2}<1\right\},\qquad
 a=\begin{cases}
 R &\text{for a boundary singularity},\\
 2R &\text{for an interior singularity}.
 \end{cases}
\]
Indeed, $|t|\le 1-\delta$ on the support for some $\delta>0$,
and $|y|^2+(z-R)^2$ is bounded there independently of $R$. In the first case $D\subset\half$ and $0\in\partial D$.
In the second $0\in D$.

Take a sequence of distinct points $z_i$ dense in $(L,R+a)$.
As in the approximation by supports of codimension two in
\cite[Sections~4--5]{DSZ}, we use logarithmic cutoffs, here
around $\{t=0,\ z=z_i\}$. Fix $N$ and put $\rho_i=(t^2+(z-z_i)^2)^{1/2}$. Choose a smooth $\eta$
with $0\le\eta\le1$, equal to zero on $(-\infty,0]$ and to one on
$[1,\infty)$. For $0<\varepsilon<e^{-1}$ let
\[
 \chi_{i,\varepsilon}(t,z)=
 \eta\left(\frac{\log(\rho_i/\varepsilon^2)}
                 {\log(1/\varepsilon)}\right),\qquad
 P_\varepsilon(t,z)=\prod_{i=1}^N\chi_{i,\varepsilon}(t,z),
\]
with $\chi_{i,\varepsilon}=0$ at $\rho_i=0$. Take the disks
$\rho_i\le\varepsilon$, $1\le i\le N$, disjoint. On the transition annulus
$\varepsilon^2<\rho_i<\varepsilon$ we have
\begin{equation}\label{eq:cutoffderivs}
 |\nabla\chi_{i,\varepsilon}|\le
 \frac{c}{\rho_i\log(1/\varepsilon)},\qquad
 |D^2\chi_{i,\varepsilon}|\le
 \frac{c}{\rho_i^2\log(1/\varepsilon)} .
\end{equation}
Since $U$ is smooth and odd, $|U|\le c|t|\le c\rho_i$.
Integrating first in the bounded $y$-projection of the support
and then in polar coordinates in $(t,z-z_i)$ gives
\begin{equation}\label{eq:logcost}
 \|U D^2\chi_{i,\varepsilon}\|_2^2+
 \||\nabla U|\,|\nabla\chi_{i,\varepsilon}|\|_2^2
 \le\frac{c}{\log^2(1/\varepsilon)}
     \int_{\varepsilon^2}^{\varepsilon}\frac{d\rho}{\rho}
 =\frac{c}{\log(1/\varepsilon)} .
\end{equation}
The lower order terms tend to zero by \eqref{eq:cutoffderivs}, and
terms without derivatives of the cutoff by shrinking support.
Thus, $UP_\varepsilon\to U$ in $H^2$ for fixed $N$. Choose
$\varepsilon=\varepsilon_N$ small enough that
$U_N=UP_{\varepsilon_N}$ still satisfies
$\|\Delta U_N\|_2^2<250\|U_N\|_2^2$.

Let $\theta$ be smooth with $0\le\theta\le1$, equal to zero on
$(-\infty,L]$ and to one on $[2L,\infty)$. For $N\ge2$ set
\[
 b_N(t,z)=\frac1N+\left(1-\frac1N\right)\theta(z)
                    P_{\varepsilon_N^3}(t,z),\qquad
 F_N(t,y,z)=(t,b_N(t,z)y,z),\qquad \Omega_N=F_N(D).
\]
The smaller cutoff radius ensures that the deformation near
each $(0,z_i)$ takes place where $U_N$ already vanishes.
Since $b_N\ge1/N$, division by $b_N(t,z)$ in the $y$ variables
gives a smooth inverse on $\R^n$. Thus, $\Omega_N$ is smooth,
connected and diffeomorphic to a ball. It is symmetric in $t$,
lies in $D$ and has the same position relative to the origin as
$D$, since $F_N$ fixes $0$. On $\operatorname{supp}U_N$ we have
$z>2L$ and $\rho_i\ge\varepsilon_N^2>\varepsilon_N^3$ for all
$i\le N$. Hence $F_N$ is the identity there and
$U_N\in C_c^\infty(\Omega_N)$. In particular,
\begin{equation}\label{eq:odd250}
 \beta_{\rm odd}(\Omega_N)\le Q(U_N)/\|U_N\|_2^2<250 .
\end{equation}
On the other hand, the definition of $b_N$ gives
\begin{equation}\label{eq:narrow}
 |y|\le a/N \quad\text{for }(t,y,z)\in\overline{\Omega_N}
 \quad\text{with } z\le L\ \text{or } (t,z)\in\{(0,z_i):1\le i\le N\}.
\end{equation}

\subsection{Separation of the even and odd infima}
\begin{proof}[Proof of Theorems~\ref{th:attainment} and~\ref{th:interior}]
For $n\ge3$ in the boundary case and $n\ge5$ in the interior case,
we claim that
\begin{equation}\label{eq:limiteven}
 \liminf_{N\to\infty}\beta_{\rm even}(\Omega_N)
 \ge 4\pi^4-\frac{\Lambda}{L^4}>4\pi^4-1>250 .
\end{equation}
If the lower limit is finite, pass to a subsequence realizing it
and choose even $u_N\in H_0^2(\Omega_N)$ with $\|u_N\|_2=1$ and
$Q(u_N)\le\beta_{\rm even}(\Omega_N)+1/N$. Take $M$ large enough
that $\overline D\subset B_{M/2}(0)$. Lemma~\ref{lem:compact}
gives a limit $u$ of norm one, even in $t$ and supported in
$\overline D$. By \eqref{eq:narrow}, $u=0$ almost everywhere on
$\{z<L\}$, since on each set $\{z<L,\ |y|>\delta\}$ the extensions vanish
for $N>a/\delta$ and $\{y=0\}$ has measure zero for $n\ge3$.
Thus, $u$ vanishes near $0$. In particular,
\[
 u\in H^2(\R^n),\qquad Q(u)\le\liminf_N Q(u_N),\qquad
 \Lambda\||x|^{-2}u\|_2^2\le\Lambda/L^4 .
\]

We show that the trace of $u$ on $\{t=0\}$ vanishes. Fix $i$
and a bounded open set $K\Subset\R^{n-2}\setminus\{0\}$.
By \eqref{eq:narrow}, for all sufficiently large $N$ the zero
extension of $u_N$ vanishes in a neighbourhood of
$\{(0,y,z_i):y\in\overline K\}$. To pass to the limit, let $A$
be a small disk about $(0,z_i)$ in the $(t,z)$ plane with
$\overline A\subset\{z>0\}$. The embedding $H^2(A)\hookrightarrow
C^0(\overline A)$ gives
\[
 \int_K |w(0,y,z_i)|^2\,dy
 \le c_A\int_K\|w(\cdot,y,\cdot)\|_{H^2(A)}^2\,dy .
\]
This bounded trace map preserves weak convergence, so the weak
$H^2$ convergence away from $0$ gives $u(0,y,z_i)=0$ for almost
every $y\in K$. Exhausting $\R^{n-2}\setminus\{0\}$ and using
countability, we obtain this equality for all $i$ on a common
set of full measure in $y$. For almost every such $y$ the slice
$u(\cdot,y,\cdot)$ belongs to $H^2(\R^2)$ and is continuous.
Density of the $z_i$ and the support restriction $L\le z\le R+a$
therefore give $u(0,y,z)=0$ for all $z$ on these slices.
By Fubini this value at $t=0$ agrees for almost every $(y,z)$
with the value of the continuous one-dimensional representative
in $t$, since the two representatives agree for almost every $t$.

For almost every $(y,z)$ the $H^2(\R)$ slice in $t$ is even,
so its derivative at zero also vanishes. It is supported in
$[-1,1]$, hence clamped on both $(-1,0)$ and $(0,1)$. Applying
\eqref{eq:clampedinterval} and using the zero extension, we find
\[
 \|\Delta u\|_2^2=\|D^2u\|_2^2\ge\|\partial_{tt}u\|_2^2
 \ge4\pi^4\|u\|_2^2=4\pi^4 .
\]
This proves \eqref{eq:limiteven}, since $\Lambda/L^4<1$.
By \eqref{eq:odd250} the odd infimum is strictly smaller for
all sufficiently large $N$. Fixing one such $N$ and applying
Lemma~\ref{lem:odd} proves both assertions in their respective
dimensions. Every nonzero real odd minimizer changes sign.
\end{proof}

\subsection{The planar boundary singularity}
In the upper half-plane use $(x,y)=r(\cos\theta,\sin\theta)$,
$0<\theta<\pi$, and let
\[
 D=\{(x,y):x^2+((y-2)/2)^2<1\}.
\]
Evenness and oddness refer to reflection $(x,y)\mapsto(-x,y)$.
We first impose finitely many point constraints on the vertical
diameter of $D$, then replace the points by small circular holes.
For vibrating plates, Lindsay, Hao and Sommese \cite{LHS}
derived the point constraints that arise as clamped patches shrink
to points. Lindsay, Quaife and Wendelberger \cite{LQW} studied
numerically how the placement of such constraints affects the
vibration modes, in particular for elliptical plates.
Here we must also control concentration at the boundary point $0$.

In this case $\gamma=-1$ and \eqref{eq:bounds} gives $C_2\le11/3$.
If $\varphi\in H_0^2(0,\pi)$ satisfies
$\varphi(\pi/2)=\varphi'(\pi/2)=0$, both restrictions are clamped.
Using \eqref{eq:clampedinterval} with $\ell=\pi/2$ yields
$\|\varphi''\|_2\ge8\|\varphi\|_2$ and therefore
\begin{equation}\label{eq:quarters}
 \|\varphi''+\varphi\|_2^2\ge49\|\varphi\|_2^2 .
\end{equation}

The number $350$ below lies between the odd trial quotient
$1335/4$ in \eqref{eq:planartrial} and the lower bound $(136/147)4\pi^4$ for the limiting
even functions.

\begin{lemma}\label{lem:points}
There are finitely many distinct points $p_1,\ldots,p_N$ on the
open vertical diameter of $D$ such that
\[
 Q(u)\ge350\|u\|_2^2
\]
for every even $u\in H_0^2(D)$ vanishing at those points.
\end{lemma}

\begin{proof}[Proof of Lemma~\ref{lem:points}]
Choose a sequence of distinct points dense on the open vertical
diameter. Point values are well defined by the embedding of $H^2$
into $C^0$ in the plane. If the conclusion fails, for each $j$ there
exists an even $u_j\in H_0^2(D)$ with
\[
 u_j(p_1)=\cdots=u_j(p_j)=0,\qquad
 \|u_j\|_2=1,\qquad Q(u_j)<350 .
\]
Apply Lemma~\ref{lem:compact} with $M=10$ and write
$u_j=rv_j(\tau,\theta)$, $u=rv(\tau,\theta)$. The limit is even,
has norm one and is supported in $\overline D$. On each compact
annulus away from the origin the weak $H^2$ convergence implies
convergence of point values in dimension two. Hence $u(p_i)=0$
for every $i$, and continuity gives vanishing on the open
vertical diameter. The angular traces of $v$ are clamped by
weak convergence. For almost every $\tau$ we have
$v(\tau,\pi/2)=v_\theta(\tau,\pi/2)=0$, the derivative vanishing
by evenness and $H^2$ regularity of the angular slice. Thus,
\eqref{eq:truncated} and \eqref{eq:quarters} give
\begin{equation}\label{eq:evenbound}
 350\ge\mathcal E_T(v)-C_2\int_0^T\|v\|_2^2\,d\tau
 \ge(1-C_2/49)\mathcal E_T(v)
 \ge\frac{136}{147}\mathcal E_T(v).
\end{equation}
Letting $T\to\infty$ in \eqref{eq:evenbound} gives $\mathcal E_\infty(v)<\infty$.
By \eqref{eq:quarters}, $v$ is also square integrable on the cylinder.
The derivative estimates from \eqref{eq:stripenergy} now give $v\in H^2$ globally.

To pass through the pole, take a smooth cutoff $\chi$ equal to $1$
on $[0,1]$ and $0$ on $[2,\infty)$. Then $\chi(\tau/k)v$ tends to $v$
in cylindrical $H^2$. The inverse transforms, extended by zero, belong
to $H^2(\R^2)$ since they vanish near the pole and the outer circle
and have clamped traces on the diameter of the half-ball. On these
annuli \eqref{eq:cylinder} holds by density. Thus, the transforms
and their Laplacians are Cauchy in $L^2$. The identity
$\int_{\R^2}|D^2w|^2=\int_{\R^2}|\Delta w|^2$ and interpolation show
that they converge in $H^2(\R^2)$ to $u$, with
$\|\Delta u\|_2^2=\mathcal E_\infty(v)$.

For almost every $y$, the horizontal slice of $u$ belongs to $H^2(\R)$,
vanishes outside $[-1,1]$ and has zero value and derivative at $x=0$
by the diameter condition and evenness. It is clamped on each of
$(-1,0)$ and $(0,1)$. Applying \eqref{eq:clampedinterval} gives
\[
 \mathcal E_\infty(v)=\int_{\R^2}|D^2u|^2\,dx\,dy
 \ge\int_{\R^2}|u_{xx}|^2\,dx\,dy\ge4\pi^4\|u\|_2^2=4\pi^4 .
\]
This contradicts \eqref{eq:evenbound}, since $(136/147)4\pi^4>350$.
\end{proof}

\begin{proof}[Proof of Theorem~\ref{th:attainment}]
For $n=2$, consider the odd trial function
\[
 U(x,y)=x\big(1-x^2-((y-2)/2)^2\big)^2\quad\text{on }D.
\]
Both traces vanish on $\partial D$, so $U\in H_0^2(D)$.
With $z=(y-2)/2$, integration over the unit disk gives
\begin{equation}\label{eq:planartrial}
 \int_D U^2\,dx\,dy=\frac{\pi}{30},\qquad
 \int_D|\Delta U|^2\,dx\,dy=\frac{89\pi}{8},\qquad
 \frac{\|\Delta U\|_2^2}{\|U\|_2^2}=\frac{1335}{4}<350 .
\end{equation}
Indeed, $\Delta U=x(21x^2+15z^2-13)$ and the integral of
$x^{2i}z^{2j}$ over the unit disk is
$\Gamma(i+1/2)\Gamma(j+1/2)/\Gamma(i+j+2)$.

Fix the points from Lemma~\ref{lem:points}. Use the cutoffs
$\chi_{i,\varepsilon}$ of Section~\ref{subsec:geometry} with
$\rho_i=|(x,y)-p_i|$ and the closed $\varepsilon$-disks disjoint
and contained in $D$. Since $U(p_i)=0$ and $|\nabla U|$ is bounded,
estimate \eqref{eq:logcost} in the two variables $x,y$ gives
$U_\varepsilon=U\prod_{i=1}^N\chi_{i,\varepsilon}\to U$ in
$H^2(D)$. Each cutoff is even in $x$, so $U_\varepsilon$ is odd.

By \eqref{eq:planartrial}, we may fix $\varepsilon$ so small that
$\|\Delta U_\varepsilon\|_2^2<350\|U_\varepsilon\|_2^2$ and set
\[
 \Omega=D\setminus\bigcup_{i=1}^N\overline{B_{\varepsilon^2/2}(p_i)} .
\]
This is a smooth connected bounded domain with the same boundary as
$D$ near $0$. We have $U_\varepsilon\in H_0^2(\Omega)$ since it
vanishes in neighborhoods of all the holes. Every even function in
$H_0^2(\Omega)$ extends by zero to an even function in $H_0^2(D)$
vanishing at all the $p_i$. By Lemma~\ref{lem:points},
\[
 \inf_{\substack{0\ne u\in H_0^2(\Omega)\\u\ {\rm odd}}}
 \frac{Q(u)}{\|u\|_2^2}
 \le\frac{\|\Delta U_\varepsilon\|_2^2}{\|U_\varepsilon\|_2^2}
 <350\le
 \inf_{\substack{0\ne u\in H_0^2(\Omega)\\u\ {\rm even}}}
 \frac{Q(u)}{\|u\|_2^2}.
\]
Lemma~\ref{lem:odd} now gives attainment and oddness of every
minimizer. In particular, every real minimizer changes sign.
\end{proof}

\noindent\textbf{Use of AI.}
AI tools were used during the preparation of this manuscript.
The main mathematical arguments were developed and verified
by the author.


\begin{thebibliography}{GGS10}

\bibitem[ABF19]{ABF}
P.~R.~S. Antunes, D. Buoso and P. Freitas,
\href{https://doi.org/10.1137/19M1249606}{\emph{On the behavior of
clamped plates under large compression}},
SIAM J. Appl. Math. \textbf{79} (2019), 1872--1891.

\bibitem[Bar24]{BarReview}
G. Barbatis, \href{https://doi.org/10.1007/978-3-031-56732-2_1}{\emph{The
Hardy constant: a review}}, in Modern Problems in PDEs and Applications,
Springer, 2024.

\bibitem[BFT18]{BFT}
G. Barbatis, S. Filippas and A. Tertikas,
\href{https://doi.org/10.1016/j.matpur.2018.05.004}{\emph{Sharp Hardy
and Hardy--Sobolev inequalities with point singularities on the
boundary}}, J. Math. Pures Appl. (9) \textbf{117} (2018), 146--184.

\bibitem[BT06]{BT06}
G. Barbatis and A. Tertikas,
\href{https://doi.org/10.1016/j.cam.2005.06.020}{\emph{On a class of
Rellich inequalities}}, J. Comput. Appl. Math. \textbf{194} (2006),
156--172.

\bibitem[BT24]{BT24}
G. Barbatis and A. Tertikas,
\href{https://doi.org/10.4171/JST/508}{\emph{Sobolev improvements on
sharp Rellich inequalities}}, J. Spectr. Theory \textbf{14} (2024),
641--663.

\bibitem[BC25]{BC}
E. Berchio and P. Caldiroli,
\emph{Weighted Hardy--Rellich inequalities via the Emden--Fowler
transform}, \arxiv{2504.09306} (2025).

\bibitem[CM12]{CM12}
P. Caldiroli and R. Musina,
\href{https://doi.org/10.1007/s00526-011-0454-3}{\emph{Rellich
inequalities with weights}},
Calc. Var. Partial Differential Equations \textbf{45} (2012), 147--164.

\bibitem[CM26a]{CM26a}
P. Caldiroli and R. Musina,
\emph{Rellich--Poincar\'e inequalities and improved Rellich
inequalities}, \arxiv{2611.05343v2} (2026).

\bibitem[CM26b]{CM26b}
P. Caldiroli and R. Musina,
\emph{Linear biharmonic Dirichlet problems on perturbed cones
involving the Rellich potential}, \arxiv{2612.11285v1} (2026).

\bibitem[CA23]{CA}
H. Cheikh Ali,
\href{https://doi.org/10.3934/cpaa.2023112}{\emph{Fourth order
Hardy--Sobolev equations: Singularity and doubly critical exponent}},
Commun. Pure Appl. Anal. \textbf{22} (2023), 3267--3294.

\bibitem[DSZ26]{DSZ}
G. Dai, Y. Sun and Y. Zhang,
\emph{Counterexamples to the clamped-plate eigenvalue ratio conjecture},
\arxiv{2611.17606v1} (2026).

\bibitem[DNT15]{DNT}
C. De Coster, S. Nicaise and C. Troestler,
\href{https://doi.org/10.1007/s11117-015-0331-y}{\emph{Nodal properties
of eigenfunctions of a generalized buckling problem on balls}},
Positivity \textbf{19} (2015), 843--875.

\bibitem[DP21]{DP}
N.~T. Duy and L.~L. Phi,
\href{https://doi.org/10.1007/s10476-021-0095-5}{\emph{A note on the
Rellich inequality on half-space}}, Anal. Math. \textbf{47} (2021),
559--567.

\bibitem[Fal12a]{Fal12a}
M.~M. Fall,
\href{https://doi.org/10.1016/j.na.2011.09.029}{\emph{A note on Hardy's
inequalities with boundary singularities}},
Nonlinear Anal. \textbf{75} (2012), 951--963.

\bibitem[Fal12b]{Fal12b}
M.~M. Fall,
\href{https://doi.org/10.1142/S0219199712500198}{\emph{On the
Hardy--Poincar\'e inequality with boundary singularities}},
Commun. Contemp. Math. \textbf{14} (2012), 1250019.

\bibitem[FM12]{FM}
M.~M. Fall and R. Musina,
\href{https://doi.org/10.1017/S0308210510000740}{\emph{Hardy--Poincar\'e
inequalities with boundary singularities}},
Proc. Roy. Soc. Edinburgh Sect. A \textbf{142} (2012), 769--786.

\bibitem[FL26]{FL}
P. Freitas and R. Leylekian,
\href{https://doi.org/10.1016/j.matpur.2026.103867}{\emph{Extremal
problems for clamped plates under tension}},
J. Math. Pures Appl. (9) \textbf{208} (2026), Paper No.~103867.

\bibitem[GGS10]{GGS}
F. Gazzola, H.-C. Grunau and G. Sweers,
\href{https://doi.org/10.1007/s10231-009-0118-5}{\emph{Optimal Sobolev
and Hardy--Rellich constants under Navier boundary conditions}},
Ann. Mat. Pura Appl. (4) \textbf{189} (2010), 475--486.

\bibitem[Kri22]{Kri}
A. Krist\'aly,
\href{https://doi.org/10.1007/s00039-022-00606-7}{\emph{Lord Rayleigh's
conjecture for vibrating clamped plates in positively curved spaces}},
Geom. Funct. Anal. \textbf{32} (2022), 881--937.

\bibitem[LHS15]{LHS}
A.~E. Lindsay, W. Hao and A.~J. Sommese,
\href{https://doi.org/10.1098/rspa.2015.0474}{\emph{Vibrations of thin
plates with small clamped patches}},
Proc. Roy. Soc. A \textbf{471} (2015), 20150474.

\bibitem[LQW18]{LQW}
A.~E. Lindsay, B. Quaife and L. Wendelberger,
\href{https://doi.org/10.1007/s10444-017-9580-6}{\emph{A boundary integral
equation method for mode elimination and vibration confinement in thin
plates with clamped points}},
Adv. Comput. Math. \textbf{44} (2018), 1249--1273.

\bibitem[MSS15]{MSS}
G. Metafune, M. Sobajima and C. Spina,
\href{https://doi.org/10.1007/s00208-014-1075-x}{\emph{Weighted
Calder\'on--Zygmund and Rellich inequalities in $L^p$}},
Math. Ann. \textbf{361} (2015), 313--366.

\bibitem[DLMF]{DLMF}
National Institute of Standards and Technology,
\emph{NIST Digital Library of Mathematical Functions},
\url{https://dlmf.nist.gov/}. Formulas
\href{https://dlmf.nist.gov/5.11.E13}{5.11.13},
\href{https://dlmf.nist.gov/15.4.E28}{15.4.28},
\href{https://dlmf.nist.gov/15.5.E1}{15.5.1} and
\href{https://dlmf.nist.gov/15.8.E1}{15.8.1}.

\bibitem[Owe99]{Owen}
M.~P. Owen,
\href{https://doi.org/10.1017/S0308210500013160}{\emph{The
Hardy--Rellich inequality for polyharmonic operators}},
Proc. Roy. Soc. Edinburgh Sect. A \textbf{129} (1999), 825--839.

\bibitem[Rel56]{Rellich}
F. Rellich, \emph{Halbbeschr\"ankte Differentialoperatoren h\"oherer
Ordnung}, Proc. Int. Congr. Math. (Amsterdam, 1954), Vol.~III,
Noordhoff, Groningen, 1956, 243--250.

\bibitem[Sha75]{Shaker}
F.~J. Shaker,
\href{https://ntrs.nasa.gov/citations/19760006440}{\emph{Effect of
axial load on mode shapes and frequencies of beams}},
NASA Technical Note D-8109 (1975).

\bibitem[TZ07]{TZ}
A. Tertikas and N.~B. Zographopoulos,
\href{https://doi.org/10.1016/j.aim.2006.05.011}{\emph{Best constants
in the Hardy--Rellich inequalities and related improvements}},
Adv. Math. \textbf{209} (2007), 407--459.

\end{thebibliography}
\end{document}